\documentclass[11pt]{article}
\usepackage{amsmath,amssymb}
\usepackage{booktabs, tabularx, float}
\usepackage{authblk}
\usepackage{color}
\usepackage{mathrsfs}
\usepackage{mathptmx}
\usepackage{verbatim}
\usepackage{epsfig}
\usepackage{CJK}
\usepackage{bm}
\usepackage{amsfonts}
\usepackage{amsthm}
\input{epsf.sty}
\usepackage{epsfig}
\usepackage[scr=boondox]{mathalfa}
\usepackage{framed}

\usepackage[title]{appendix}

\def\<{\langle}
\def\>{\rangle}

\def\be{\begin{equation}}
\def\ee{\end{equation}}
\def\ba{\begin{array}}
\def\ea{\end{array}}

\newtheorem{theorem}{Theorem}[section]
\newtheorem{lemma}{Lemma}[section]
\newtheorem{proposition}{Proposition}[section]
\newtheorem{corollary}{Corollary}[section]
\theoremstyle{definition}
\newtheorem{remark}{Remark}[section]

\numberwithin{equation}{section}

\newcommand{\Div}{\operatorname{div}}

\newcommand{\Q}{Q^\circ}

\usepackage{amsmath}
\usepackage{amsthm}
\usepackage{amsfonts}
\usepackage{pifont}
\usepackage{color}
\usepackage{bbm}
\usepackage{CJK}
\usepackage{mathrsfs}
\usepackage{fancyhdr}
\usepackage{graphicx}
\usepackage{pdfsync}
\usepackage{psfrag}
\usepackage{time}
\usepackage{txfonts}
\usepackage{tikz-cd}

\usepackage{stmaryrd}
\usepackage{mathrsfs}
\usepackage{txfonts}
\usepackage{amsfonts}

\def\be{\begin{equation}}
\def\ee{\end{equation}}
\def\br{\begin{eqnarray}}
\def\er{\end{eqnarray}}

\title{Finite-Time Blow-Up of $C^1$ Solutions to the Incompressible Euler Equations in Higher Dimensions}

\author{ Cheng Yang\thanks{Division of Mathematical Sciences, Nanyang Technological University, 21 Nanyang Link, Singapore 637371; 
 e-mail: \tt{cheng.yang@ntu.edu.sg} }
\\
}

\date{\today}

\begin{document}

\maketitle

\begin{abstract}
We establish finite-time blow-up for classical solutions of the
incompressible Euler equations on $\mathbb R^d$ in every dimension
$d\geq 5$. More precisely, we construct divergence-free initial
velocity fields in $C^1(\mathbb R^d)\cap L^2(\mathbb R^d)$ with
$\mathbb S^{d-3}\times\mathbb S^1$ symmetry and no swirl, whose
vorticity is continuous, compactly supported, and smooth away
from the origin. The corresponding unique local classical
solutions develop unbounded velocity gradients in finite time.
Our construction exploits the correspondence between
Euler flows with
$\mathbb S^{d-3}\times\mathbb S^1$ symmetry and the lake equations in the first
quadrant with depth function $h(a,b)=a^{d-3}b$.
\end{abstract}

\tableofcontents

\section{Introduction}

In \cite{KhesinYang2021}, Khesin and the author constructed an example of finite-time collapse under the binormal flow of a product of spheres. Motivated by this example, they investigated the incompressible Euler equations in dimension \(d=m+\ell+2\) with \(\mathbb S^m\times\mathbb S^\ell\) symmetry and raised the question of whether solutions exhibiting this symmetry can likewise develop singularities in finite time. See also \cite{Yang2021, DrivasElgindi2023}.

For \emph{bi-rotational Euler flows without swirl}, Choi, Jeong,
and Lim \cite{ChoiJeongLim2025} established global well-posedness
in dimension $d=4$ under suitable decay assumptions. Egamberganov
and Lim \cite{EgamberganovLim2026} extended this result to $d=5,6$
under weighted integrability assumptions. For all $d\geq4$, Jeong
and Lim \cite{JeongLim2026} proved that vortex patches initially
separated from both coordinate axes exhibit unbounded support
growth over their maximal lifespan.

In three dimensions, axisymmetric Euler flows without swirl are
globally regular for smooth, rapidly decaying initial data
\cite{UkhovskiiYudovich1968}, but may develop finite-time
singularities from finite-energy $C^{1,\alpha}$ data for
sufficiently small $\alpha>0$
\cite{Elgindi2021,ElgindiGhoulMasmoudi2021}. For flows with swirl,
Chen and Hou \cite{ChenHouAnalysis,ChenHouNumerics} rigorously
established the boundary blow-up scenario predicted numerically
by Luo and Hou \cite{LuoHou2014}. Recent preprints also report
finite-time blow-up from smooth data on $\mathbb R^3$ and
$\mathbb T^3$ \cite{OpenAI2026,AlpogeBuckmasterCoiculescu2026}.

In higher dimensions, Miller and Tsai \cite{MillerTsai2026}
observed that the transported quantity $\omega/r^{d-2}$ for
axisymmetric flows without swirl may be unbounded even for
smooth initial data when $d\geq4$, and derived a conditional
blow-up criterion.  These developments naturally motivate the
study of singularity formation under spherical-product (bi-rotational)  symmetry.

\subsection*{Main results}

In this paper, we establish finite-time singularity formation for
classical solutions of the incompressible Euler equations in every
dimension $d\geq 5$ under spherical-product symmetry without swirl.
More precisely, we construct finite-energy initial velocity fields
of class $C^1$ whose vorticity is continuous, compactly supported,
and smooth away from the origin. The corresponding Euler flows
develop a singularity in finite time through the unbounded growth
of the velocity gradient.

Our approach exploits the correspondence between
Euler flows with spherical-product symmetry and the lake equations in the first
quadrant. We first consider the lake equations with the depth
function
$h(a,b)=a^m b, \; m>1.$
In Theorem~\ref{thm}, we construct a nonnegative, continuous, and
compactly supported initial vorticity $\omega_0$, smooth away from
the origin, whose associated Biot--Savart velocity is of class
$C^1$ and has finite weighted kinetic energy. We prove that the
corresponding classical solution exists locally in time but cannot
be continued throughout the interval $[0,1]$. A distinctive feature
of our construction is that, although the initial vorticity is
continuous, the initial potential vorticity
$q_0(a,b)=\frac{\omega_0(a,b)}{a^m b}$
is unbounded near the origin.

Lifting these solutions to $\mathbb R^{m+3}$, we obtain our main
result for the incompressible Euler equations. Specifically,
Theorem~\ref{thm:euler-breakdown} establishes that, for every
integer $d\geq 5$, there exists a divergence-free, swirl-free,
$\mathbb S^{d-3}\times\mathbb S^1$-symmetric initial velocity field
$U_0\in C^1(\mathbb R^d)\cap L^2(\mathbb R^d)$
for which the unique local classical solution has a finite maximal
lifespan $0<T_*<\infty$ and satisfies
\[
    \int_0^{T_*}
    \|\nabla U(t)\|_{L^\infty(\mathbb R^d)}\,dt=\infty.
\]
In particular,
\[
    \limsup_{t\uparrow T_*}
    \|\nabla U(t)\|_{L^\infty(\mathbb R^d)}=\infty.
\]
Thus, finite-time singularity formation persists under
spherical-product symmetry even in the absence of swirl and for
initial data of finite kinetic energy.


\medskip


\section{Preliminaries: The Lake Equations}

Let $\Omega\subset\mathbb{R}^2$ be a domain with a time-independent
depth function $h=h(x)>0$ in $\Omega$, possibly vanishing on
$\partial\Omega$. The inviscid lake equations for the horizontal
velocity $v$ and surface pressure $p$ are
\begin{equation}
\begin{cases}
\partial_t(hv)+\operatorname{div}(hv\otimes v)+h\nabla p=0
    & \text{in }\Omega,\\
\operatorname{div}(hv)=0 & \text{in }\Omega,\\
(hv)\cdot n=0 & \text{on }\partial\Omega,
\end{cases}
\end{equation}
where $n$ denotes the outward unit normal. By the weighted
divergence-free constraint, the momentum equation reduces to
\[
    \partial_t v+(v\cdot\nabla)v+\nabla p=0.
\]
For constant depth, the system recovers the two-dimensional
incompressible Euler equations.

Defining the vorticity $\omega=\partial_1v_2-\partial_2v_1$
and the potential vorticity $q=\omega/h$, we obtain, by taking
the curl of the momentum equation,
\begin{equation}
    \partial_t\omega+\operatorname{div}(v\omega)=0
    \quad\Longleftrightarrow\quad
    \partial_t q+v\cdot\nabla q=0.
\end{equation}
In particular, the potential vorticity is conserved along
fluid trajectories.

On a simply connected domain, we introduce a streamfunction
$\psi$ satisfying
\begin{equation}
    hv=\nabla^\perp\psi,
    \qquad
    \operatorname{div}\!\left(\frac{1}{h}\nabla\psi\right)=\omega,
\end{equation}
where $\nabla^\perp=(-\partial_2,\partial_1)$. The boundary
condition implies that $\psi$ is constant on each connected
component of $\partial\Omega$. When $h$ vanishes at the shoreline,
the associated elliptic operator becomes singular.

Smooth solutions with suitable decay at infinity conserve the
kinetic energy
\begin{equation}
    E=\frac12\int_\Omega h|v|^2\,dx
    =\frac12\int_\Omega\frac{|\nabla\psi|^2}{h}\,dx.
\end{equation}
Moreover, since the flow preserves the measure $h\,dx$ and
transports $q$, the Casimir functionals
\begin{equation}
    \mathcal{C}_\Phi[\omega]
    =\int_\Omega h\,\Phi\!\left(\frac{\omega}{h}\right)\,dx
\end{equation}
are conserved whenever the integrals are finite. In particular,
taking $\Phi(s)=s^2/2$ yields conservation of the weighted
enstrophy
$\mathcal{E}_h[\omega]=\frac12\int_\Omega\frac{\omega^2}{h}\,dx.$

\section{Euler flows with $\mathbb{S}^m\times\mathbb{S}^{\ell}$ symmetry}

\subsection{The stream function for depth $h(a,b)=a^m b^\ell$}

Let \(m,\ell\) be positive integers, \(s=m+\ell\) and \(d=s+2\).
Write \(X=(X',X'')\in\mathbb R^{m+1}\times\mathbb R^{\ell+1}\) and set
\(a=|X'|\), \(b=|X''|\). For a smooth $d$-dimensional Euler flow with $\mathbb S^m\times \mathbb S^\ell$ symmetry, \(u^\flat=u_a\,da+u_b\,db\), where \(u_a,u_b\) depend only on
\(a,b\) and time. Incompressibility reduces to
\(\partial_a(hu_a)+\partial_b(hu_b)=0\) in \(Q=[0,\infty)^2\).
We define the stream function \(\psi\) by
\begin{equation}\label{eq:ml-coord}
 h(u_a,u_b)=\nabla^\perp\psi=(-\partial_b\psi,\partial_a\psi),
 \qquad \psi|_{\partial Q}=0.
\end{equation}
Thus the scalar vorticity is
\(\omega_{ab}=\partial_a u_b-\partial_b u_a
=\operatorname{div}(h^{-1}\nabla\psi)\).

\begin{proposition}\label{prop:ml-stream}
Suppose that \(u\) decays at infinity and its vorticity is compactly
supported. Then
\begin{equation}\label{eq:ml-stream}
 \psi(a,b)=-C_{m,\ell}\,a^m b^\ell
 \int_Q \alpha^m\beta^\ell\,\omega_{ab}(\alpha,\beta)
 K_{m,\ell}(a,b;\alpha,\beta)\,d\alpha\,d\beta,
\end{equation}
where
\begin{equation}\label{eq:ml-kernel}
\begin{aligned}
 K_{m,\ell}(a,b;\alpha,\beta)
 &=\int_0^\pi\!\int_0^\pi
 \frac{\cos\theta\cos\phi\,\sin^{m-1}\theta\,\sin^{\ell-1}\phi}
 {D^{s/2}}\,d\theta\,d\phi,\\
 D&=a^2+\alpha^2-2a\alpha\cos\theta
     +b^2+\beta^2-2b\beta\cos\phi,\\
 C_{m,\ell}
 &=\frac{|\mathbb S^{m-1}|\,|\mathbb S^{\ell-1}|}{s\,|\mathbb S^{s+1}|}
 =\frac{\Gamma(s/2)}{\pi\,\Gamma(m/2)\Gamma(\ell/2)}.
\end{aligned}
\end{equation}
\end{proposition}

\begin{proof}
Let \(I=\{1,\ldots,m+1\}\) and \(J=\{m+2,\ldots,N\}\).
The vorticity two-form is
\[
 \Omega=du^\flat=\omega_{ab}\,da\wedge db
 =\omega_{ab}\sum_{i\in I,\,j\in J}
 \frac{X_iX_j}{ab}\,dX_i\wedge dX_j.
\]
For \(\Delta=\sum_{k=1}^N\partial_k^2\), the Newtonian potential
\(A=(-\Delta)^{-1}\Omega\) has coefficients
\begin{equation}\label{eq:ml-vp}
 A_{ij}(X)=\frac{1}{s\,|\mathbb S^{s+1}|}
 \int_{\mathbb R^N}\frac{\Omega_{ij}(Y)}{|X-Y|^s}\,dY,
 \qquad i\in I,\quad j\in J.
\end{equation}
On two-forms \(\delta=(-1)^{N+1}\star d\star\).
Since \(\delta u^\flat=0\), we have \(\delta\Omega=-\Delta u^\flat\).
Decay gives \(u^\flat=\delta A\), so
\[
 u_i=\sum_{j\in J}\partial_j A_{ij}\quad(i\in I),
 \qquad
 u_j=-\sum_{i\in I}\partial_i A_{ij}\quad(j\in J).
\]
At \(X=(ae_1,be_1)\), reflection in each transverse coordinate of
\(Y\) leaves only \(A_{1,m+2}\) in \eqref{eq:ml-vp}. Rotating back gives
\(A=F(a,b)\,da\wedge db\), where \(F(a,b)=A_{1,m+2}(ae_1,be_1)\).
Thus \(A_{ij}=FX_iX_j/(ab)\), giving
\[
 u_a=\partial_b F+\frac{\ell F}{b}=\frac{\partial_b(hF)}{h},
 \qquad
 u_b=-\partial_a F-\frac{mF}{a}=-\frac{\partial_a(hF)}{h}.
\]
Hence \(\nabla(\psi+hF)=0\) by \eqref{eq:ml-coord}. Since \(F\) is bounded
near the axes and \(\psi\) vanishes there, \(\psi=-hF\).

Write \(Y=(\alpha\xi,\beta\eta)\) with \((\xi,\eta)\in
\mathbb S^m\times\mathbb S^\ell\), \(\xi_1=\cos\theta\) and
\(\eta_1=\cos\phi\). Then \(|X-Y|^2=D\) at \(X=(ae_1,be_1)\), and
\(\Omega_{1,m+2}(Y)=\omega_{ab}(\alpha,\beta)\cos\theta\cos\phi\).
Integrating out the remaining angles in \eqref{eq:ml-vp} gives the measure
\[
 |\mathbb S^{m-1}|\,|\mathbb S^{\ell-1}|\,
 \alpha^m\beta^\ell\sin^{m-1}\theta\sin^{\ell-1}\phi\,
 d\alpha\,d\beta\,d\theta\,d\phi.
\]
Substitution into \(\psi=-hF\) proves \eqref{eq:ml-stream}.
\end{proof}

\subsection{The Biot--Savart law for depth \(h(a,b)=a^m b^\ell\)}

Let \(p=(s+2)/2\).
For \(x=(a,b)\), \(y=(\alpha,\beta)\) in \(Q\), write
\[
\begin{aligned}
 D&=a^2+\alpha^2-2a\alpha\cos\theta+b^2+\beta^2-2b\beta\cos\phi,\\
 d\nu_{m,\ell}&=\sin^{m-1}\theta\,\sin^{\ell-1}\phi\,d\theta\,d\phi,
 \qquad \mathcal A=[0,\pi)^2.
\end{aligned}
\]
Recall that the stream function is given by
\[
 \psi(x)=-C_{m,\ell}h(x)\int_Q h(y)\,\omega_{ab}(y)
 K_{m,\ell}(x,y)\,dy,
\quad C_{m,\ell}=\frac{\Gamma(s/2)}{\pi\Gamma(m/2)\Gamma(\ell/2)},
\]
where \(K_{m,\ell}(x,y)=\int_{\mathcal A}\cos\theta\cos\phi\,
D^{-s/2}\,d\nu_{m,\ell}\) and \(\omega_{ab}=\partial_a u_b-\partial_b u_a\).

\begin{proposition}\label{prop:ml-velocity}
Suppose that \(\omega_{ab}\) is bounded and compactly supported.
The velocity defined by \(h(u_a,u_b)=(-\partial_b\psi,\partial_a\psi)\)
satisfies, for every \((a,b)\in Q\),
\begin{align}
 u_a(a,b)
 &=sC_{m,\ell}\int_Q \alpha^m\beta^\ell\,\omega_{ab}(\alpha,\beta)
 \left[\int_{\mathcal A}
 \frac{\cos\theta\,(\beta-b\cos\phi)}{D^p}\,d\nu_{m,\ell}
 \right]d\alpha\,d\beta,\label{eq:ml-ua}\\
 u_b(a,b)
 &=sC_{m,\ell}\int_Q \alpha^m\beta^\ell\,\omega_{ab}(\alpha,\beta)
 \left[\int_{\mathcal A}
 \frac{\cos\phi\,(a\cos\theta-\alpha)}{D^p}\,d\nu_{m,\ell}
 \right]d\alpha\,d\beta.\label{eq:ml-ub}
\end{align}
Both integrals converge absolutely.
\end{proposition}

\begin{proof}
For \(\varepsilon>0\), replace \(D\) by \(D_\varepsilon=D+\varepsilon^2\)
in the kernel and denote the resulting kernel and stream function by
\(K_\varepsilon\) and \(\psi_\varepsilon\).
Differentiating the prefactor \(h(x)\) as well as the kernel gives
\[
 \frac{\nabla^\perp\psi_\varepsilon(x)}{h(x)}
 =C_{m,\ell}\int_Q h(y)\,\omega_{ab}(y)
 \begin{pmatrix}
  (\partial_b+\ell/b)K_\varepsilon\\
  -(\partial_a+m/a)K_\varepsilon
 \end{pmatrix}dy.
\]
Since \(\partial_bD=2(b-\beta\cos\phi)\), we have
\[
 \partial_b K_\varepsilon
 =-s\int_{\mathcal A}
 \frac{\cos\theta\cos\phi\,(b-\beta\cos\phi)}
 {D_\varepsilon^p}\,d\nu_{m,\ell}.
\]
Using \(\partial_\phi(\sin^\ell\phi)=\ell\sin^{\ell-1}\phi\cos\phi\)
and \(\partial_\phi D=2b\beta\sin\phi\), integration by parts in
\(\phi\) gives
\[
 \frac{\ell}{b}K_\varepsilon
 =s\beta\int_{\mathcal A}
 \frac{\cos\theta\sin^2\phi}{D_\varepsilon^p}\,d\nu_{m,\ell}.
\]
The endpoint terms vanish since \(\ell>0\). Since
\(\beta\sin^2\phi-(b-\beta\cos\phi)\cos\phi=\beta-b\cos\phi\),
the sum is
\[
 (\partial_b+\ell/b)K_\varepsilon
 =s\int_{\mathcal A}\frac{\cos\theta\,(\beta-b\cos\phi)}
 {D_\varepsilon^p}\,d\nu_{m,\ell}.
\]
Interchanging \((a,\alpha,m,\theta)\) and \((b,\beta,\ell,\phi)\)
and reversing the sign for \(u_b\) gives
\[
 -(\partial_a+m/a)K_\varepsilon
 =s\int_{\mathcal A}\frac{\cos\phi\,(a\cos\theta-\alpha)}
 {D_\varepsilon^p}\,d\nu_{m,\ell}.
\]

It remains to pass to the limit. Both numerators are bounded in
absolute value by \(\sqrt D\). For \(x\) in a compact subset of \(Q\)
and \(r=|x-y|\) small, \(D\gtrsim r^2+\theta^2+\phi^2\). Thus
\[
 \int_{\mathcal A} D^{-(s+1)/2}\,d\nu_{m,\ell}
 \lesssim 1+\int_0^1
 \frac{t^{s-1}}{(r^2+t^2)^{(s+1)/2}}\,dt
 \lesssim \frac1r,
\]
by polar coordinates near \((\theta,\phi)=(0,0)\).
This bound also controls \(|K_\varepsilon|\) near the diagonal.
The contribution from \(r<\delta\) is therefore \(O(\delta)\)
uniformly in \(\varepsilon\), while convergence is uniform away from
the diagonal on compact sets. Hence \(\psi_\varepsilon\to\psi\) in
\(C^1_{\mathrm{loc}}(Q)\), proving \eqref{eq:ml-ua}--\eqref{eq:ml-ub}.
\end{proof}

\subsection{Velocity reconstruction for \(h=a^m b\)}
\label{sec:lake-velocity-reconstruction}

We record one special cases of the general Biot--Savart law
in Proposition~\ref{prop:ml-velocity}. Throughout, we use the
conventions
\begin{equation}\label{eq:lake-recon-conventions}
    hu=(-\partial_b\psi,\partial_a\psi),
    \qquad
    \omega=\partial_a u_b-\partial_b u_a.
\end{equation}
For convenience, write
\[
    \mathbf{N}(\theta,\varphi)
    =
    \begin{pmatrix}
        \cos\theta(\beta-b\cos\varphi)\\
        \cos\varphi(a\cos\theta-\alpha)
    \end{pmatrix}.
\]

\begin{corollary}[Velocity formulas]
\label{prop:lake-recon-velocity}
Let \(\omega\in C_c^\infty(Q)\), where \(Q=(0,\infty)^2\).
For \(h=a^m b\), \(m\geq 1\), the velocity is
\begin{equation}\label{eq:lake-recon-amb}
\begin{aligned}
    u(a,b)
    &=(m+1)c_m\int_Q
    \alpha^m\beta\,\omega(\alpha,\beta)\\
    &\quad\times\int_{[0,\pi]^2}
    \frac{\sin^{m-1}\theta}{D^{(m+3)/2}}
    \mathbf{N}(\theta,\varphi)
    \,d\theta\,d\varphi\,d\alpha\,d\beta,
\end{aligned}
\end{equation}
where
\[
    c_m=\frac{\Gamma((m+1)/2)}
    {\pi^{3/2}\Gamma(m/2)}.
\]
Both integrals converge absolutely.
\end{corollary}

\begin{proof}
The formulas follow directly from
Proposition~\ref{prop:ml-velocity} by taking
\((m,\ell)=(m,1)\),
and observing that
$C_{m,1}=c_m.$
\end{proof}

\section{Finite-time loss of classical velocity regularity for the lake equations with depth \(a^m b\)}

Consider \(Q=[0,\infty)^2\), with interior \(\Q=(0,\infty)^2\), and let
\(h(a,b)=a^m b\). We use the convention
\[
  \omega=\partial_a u_b-\partial_b u_a,\qquad q=\omega/h
  \quad\text{in }\Q.
\]
The equations are
\begin{equation}\label{lc:eq}
  \partial_t u+u\cdot\nabla u=-\nabla p,\qquad
  \Div(hu)=0,\qquad u_a(t,0,b)=u_b(t,a,0)=0 .
\end{equation}
A classical velocity solution on a time interval \(I\) has
\(u\in C^1(I\times Q)\) and continuous \(\nabla p\), with \(u\) and
\(\nabla u\) bounded on \(J\times Q\) for every compact subinterval
\(J\subset I\). Derivatives at the axes are understood by continuous
extension from \(\Q\). The potential vorticity is defined in the interior.

\paragraph{The Biot--Savart kernel.}
For an integer \(m>1\), write \(x=(a,b)\), \(y=(\alpha,\beta)\), and
\(\mathcal K w(x)=\int_Q K(x,y)w(y)\,dy\).
The lift has dimension \(d=m+3\). Write
\(Z=(X,Y)\in\mathbb R^{m+1}\times\mathbb R^2\),
\(a=|X|\), \(b=|Y|\). Its velocity and vorticity two-form are
\[
 U(Z)=\left(u_a(a,b)\frac X a,\ u_b(a,b)\frac Y b\right),
 \qquad \Omega=d(U^\flat)=\omega(a,b)\,da\wedge db ,
\]
where \(U^\flat\) is the Euclidean one-form associated with \(U\).
These identities hold off the two axes and determine the lift by
continuity whenever the fields extend continuously.

With this convention the Cartesian inversion and the mixed entries are
\[
 U_j=\sum_k\partial_k\Delta^{-1}\Omega_{kj},\qquad
 \Omega_{j,m+1+k}=\omega X_jY_k/(ab).
\]
The kernel of \(\nabla\Delta^{-1}\) is \(Z/(|\mathbb S^{d-1}|\,|Z|^d)\).
Integrating over both spheres gives, for \(x\ne y\),
\begin{align}
 K(x,y)&=\kappa_m\alpha^m\beta
 \int_0^\pi\!\!\int_0^\pi
 \frac{\sin^{m-1}\theta}{\mathcal D^{(m+3)/2}}
 \begin{pmatrix}
 \cos\theta\,(\beta-b\cos\phi)\\
 \cos\phi\,(a\cos\theta-\alpha)
 \end{pmatrix}
 \,d\theta\,d\phi,\label{lc:kernel}\\
 \mathcal D&=|x-y|^2+2a\alpha(1-\cos\theta)+2b\beta(1-\cos\phi),
 \qquad \kappa_m=\frac{2|\mathbb S^{m-1}|}{|\mathbb S^{m+2}|}.
 \notag
\end{align}
Each component of the numerator is bounded in absolute value by
\(\sqrt{\mathcal D}\). For \(r=|x-y|\) we have
\(\mathcal D\gtrsim r^2+\alpha^2\theta^2+\beta^2\phi^2\).
Indeed, if \(a\ge\alpha/2\) use \(1-\cos\theta\gtrsim\theta^2\),
and otherwise use \(\alpha\le2r\). The same argument applies to \(\phi\).
For \(\alpha\beta>0\) set \(v=\alpha\theta\), \(w=\beta\phi\). Then
\begin{equation}\label{lc:size}
 |K(x,y)|\lesssim_m\int_0^\infty\!\!\int_0^\infty
 \frac{v^{m-1}\,dv\,dw}{(r^2+v^2+w^2)^{(m+2)/2}}
 \lesssim_m \frac1r .
\end{equation}
Fix \(C_K\) such that \(|K(x,y)|\le C_K/r\).

For sources on the axes the bound follows directly from \eqref{lc:kernel}.
The kernel also satisfies \(K(\lambda x,\lambda y)=\lambda^{-1}K(x,y)\)
for \(\lambda>0\). Indeed, the prefactor, vector numerator and denominator
in \eqref{lc:kernel} scale with powers \(m+1\), \(1\) and \(m+3\), respectively.

The next lemma controls the velocity generated by a finite sum of packets
near the corner. Its comparison estimate remains valid even when the total
potential vorticity $q=\omega/h$ is unbounded.


\begin{lemma}[Uniform Taylor estimate at the corner]\label{lem:corner-taylor}
Let \(m>1\) be an integer, \(Q=[0,\infty)^2\), \(h(a,b)=a^m b\), and
\(c=(m+1)/2\). Let \(\mathcal K\) be the Biot--Savart
operator of the lake equation for \(\omega=\partial_a u_b-\partial_b u_a\). For
\(y=(\alpha,\beta)\ne0\) set
\[
 F(y)=(m+3)\frac{\alpha^{m+1}\beta^2}{|y|^{m+5}},
 \qquad J(w)=\int_Q F(y)w(y)\,dy .
\]
Suppose \(0\le w\le Lh\) almost everywhere on \(Q\), with \(L<\infty\)
and \(M=\int_Q w(y)\,dy<\infty\). Then 
$$
0\le J(w)\le C_m(L+M)$$
and,
for \(x=(a,b)\in Q\) with \(|x|\le1/4\),
\begin{equation}\label{lc:taylor}
 \big|\mathcal K w(x)-J(w)(a,-cb)\big|
 \le C_{\rm lin}(L+M)|x|^2 .
\end{equation}
Both constants depend only on \(m\). Moreover, if \(\omega\ge w\) and
\(u=\mathcal K\omega\) is \(C^1\) near the corner, then
\begin{equation}\label{lc:comparison}
 \partial_a u_a(0,0)\ge J(w).
\end{equation}
\end{lemma}

\begin{proof}
The angular formula for \(K\) gives, for \(y\ne0\),
\begin{equation}\label{lc:F}
 K(0,y)=0,\qquad D_xK(0,y)=F(y)\operatorname{diag}(1,-c).
\end{equation}
Indeed, the odd angular moments vanish, and the averages of
\(\cos^2\theta\) and \(\cos^2\phi\) on \(\mathbb S^m\) and
\(\mathbb S^1\) are \(1/(m+1)\) and \(1/2\), respectively.
The factor \(m+3\) in \(F\) follows from
\(2\pi|\mathbb S^m|=(m+1)|\mathbb S^{m+2}|\).

Decompose
\[
J(w)
=
\int_{|y|\le1}F(y)w(y)\,dy
+
\int_{|y|>1}F(y)w(y)\,dy.
\]
Here and below, all integration regions involving \(y\) are understood to be intersected with \(Q\).

Since \(F(y)\le C_m|y|^{-2}\) and \(w(y)\le L|y|^{m+1}\), splitting at
\(|y|=1\) gives
\[
\int_{|y|\le1}F(y)w(y)\,dy
\le C_m L
\int_{|y|\le1}|y|^{-2}|y|^{m+1}\,dy
=C_m L
\int_{|y|\le1}|y|^{m-1}\,dy.
\]
Using polar coordinates in the quadrant,
\[
\alpha=s\cos\vartheta,\qquad
\beta=s\sin\vartheta,\qquad
dy=s\,ds\,d\vartheta,
\]
with \(0\le\vartheta\le\pi/2\), we obtain
\[
\int_{|y|\le1}F(y)w(y)\,dy
\le C_m L
\int_0^{\pi/2}\int_0^1 s^{m-1}s\,ds\,d\vartheta
=C_m L\frac{\pi}{2}
\int_0^1s^m\,ds
\]
For \(|y|>1\), we have \(|y|^{-2}\le1\), so
\[
\int_{|y|>1}F(y)w(y)\,dy
\le C_m\int_{|y|>1}|y|^{-2}w(y)\,dy
\le C_m\int_{|y|>1}w(y)\,dy
\le C_mM.
\]
Hence,
\[
 J(w)\le C_m\left(L\int_0^1 s^m\,ds+M\right)\le C_m(L+M).
\]

Let \(0<r=|x|\le1/4\) and put \(R(x,y)=K(x,y)-D_xK(0,y)x\).
By \eqref{lc:F}, the error in \eqref{lc:taylor} is the norm of
\(\int_Q R(x,y)w(y)\,dy\).
For \(|y|>2r\) and \(|\xi|\le r\), homogeneity of degree \(-1\) gives
\[
 |D_x^2K(\xi,y)|=|y|^{-3}
 \left|D_x^2K\left(\frac{\xi}{|y|},\frac{y}{|y|}\right)\right|
 \le C_m|y|^{-3}.
\]
Indeed, the normalized arguments are separated by at least \(1/2\),
so the angular integrand has uniformly bounded second derivatives there.
Since \(|\xi|\le r\) and \(|y|>2r\),
\[
\left|\frac{\xi}{|y|}\right|\le\frac12,
\qquad
\left|\frac{y}{|y|}\right|=1.
\]
In particular,
\[
\left|
\frac{\xi}{|y|}-\frac{y}{|y|}
\right|
\ge1-\frac12=\frac12.
\]
The normalized variables therefore belong to the compact set
$
\mathcal A=
\left\{(X,Y)\in Q\times Q:
|X|\le\frac12,\ |Y|=1\right\}.
$
On this set,
\[
\mathcal D(X,Y)\ge |X-Y|^2\ge\frac14.
\]
Thus the denominator in the angular integral is uniformly separated from zero. Differentiating the kernel twice under the integral sign gives a continuous function on \(\mathcal A\), and hence
\[
\sup_{(X,Y)\in\mathcal A}|D_X^2K(X,Y)|\le C_m.
\]

For fixed \(y\) satisfying \(|y|>2r\), Taylor's theorem with integral remainder gives
\[
\begin{aligned}
K(x,y)
={}&K(0,y)+D_xK(0,y)x\\
&+\int_0^1(1-t)D_x^2K(tx,y)[x,x]\,dt.
\end{aligned}
\]
Here \(D_x^2K(tx,y)[x,x]\) denotes the second derivative applied to the pair of vectors \(x,x\).
Therefore,
\[
R(x,y)=
\int_0^1(1-t)D_x^2K(tx,y)[x,x]\,dt.
\]
Since
\(
|tx|\le |x|=r,
\)
estimate $ |D_x^2K(\xi,y)|\le C_m|y|^{-3}$ implies
\[
|R(x,y)|
\le |x|^2\int_0^1(1-t)|D_x^2K(tx,y)|\,dt
\le C_m r^2|y|^{-3}\int_0^1(1-t)\,dt
=\frac{C_m}{2}r^2|y|^{-3}.
\]
Absorbing the factor \(1/2\) into the constant, we obtain
\[
|R(x,y)|\le C_m r^2|y|^{-3},
\qquad |y|>2r.
\]
Thus
\[
 \int_{|y|>2r}|R(x,y)|w(y)\,dy
 \le C_m r^2\left(L\int_{2r}^1 s^{m-1}\,ds+M\right)
 \le C_m(L+M)r^2 .
\]

For \(|y|\le2r\),  recall that
\(
R(x,y)=K(x,y)-D_xK(0,y)x.
\)
By the triangle inequality and use \(|K(x,y)|\le C_m|x-y|^{-1}\) and
\eqref{lc:F},
\[
\begin{aligned}
|R(x,y)|
&\le |K(x,y)|+|D_xK(0,y)x|\\
&\le |K(x,y)|+|D_xK(0,y)||x|
\le C_m\left(
\frac1{|x-y|}+\frac{r_0}{|y|^2}
\right).
\end{aligned}
\]
Since \(B(0,2r)\subset B(x,3r)\), we obtain
\begin{align*}
 \int_{|y|\le2r}|R(x,y)|w(y)\,dy
 &\le C_m L\left(r^{m+1}\int_{|z|\le3r}\frac{dz}{|z|}
         +r\int_0^{2r}s^m\,ds\right)\\
 &\le C_m L r^{m+2}.
\end{align*}
Here the \(z\)-integral is over the full disk and equals \(6\pi r\).
Adding the two bounds proves \eqref{lc:taylor}, since \(r^{m+2}\le r^2\).
At \(x=0\) the estimate follows from \eqref{lc:F}.

Finally, \(K_a((a,0),y)\ge0\) by pairing \(\theta\) with
\(\pi-\theta\) in the angular integral. For \(0<a\le1/4\),
\[
 \frac{u_a(a,0)}a \ge \frac{(\mathcal K w)_a(a,0)}a
 \ge J(w)-C_{\rm lin}(L+M)a .
\]
Since \(u_a(0,0)=0\), letting \(a\downarrow0\) proves \eqref{lc:comparison}.
\end{proof}

\begin{theorem}\label{thm}
For each integer \(m>1\) there exists a nonnegative
\(\omega_0\in C_c(Q)\), smooth off the origin, whose Biot--Savart velocity
is \(C^1\) and has finite weighted kinetic energy. A local classical velocity
solution exists, but no such solution can persist on the entire interval
\([0,1]\). The initial \(q_0\) is smooth in \(\Q\) and unbounded near the
origin.
\end{theorem}

\begin{proof}
Fix \(m>1\) and put
\[
  c=\frac{m+1}{2},\qquad D=c+1=\frac{m+3}{2},\qquad
  g=c-1=\frac{m-1}{2}>0.
\]
The linear flow at the corner with accumulated strain \(s\) maps
\((a,b)\) to \((e^s a,e^{-cs}b)\). At \(s=n\), a packet initially at
scales \((R e^{-Dn},R)\) thus has both coordinates of order \(R e^{-cn}\).
We place many copies of this packet at different radii. We will control
the deviation from the linear flow on at least half the mass of each
copy and prove that the times needed for successive unit increments
of strain have a finite sum.

\medskip
\noindent\textbf{1. Choice of a single initial datum.}
Fix \(0\le f\in C_c^\infty((1,2)^2)\) with \(\int f=1\) and write
$$
C_f=\sup_{1<v,w<2}\frac{f(v,w)}{v^m w}>0.
$$
Define
\[
 \mathcal R_m=\left[\tfrac34 e^{-c},\tfrac94 e\right]^2,
 \qquad b_m=\tfrac12\min_{\mathcal R_m}F>0.
\]
The constant \(b_m\) measures the strain from half a packet after rescaling.
For the mean trajectory error we will use the constant
\[
 C_0=100 C_{\rm lin}+60\pi\,10^{m+1} C_K C_f.
\]
First choose \(A>0\) so large that
\begin{equation}\label{lc:deadline}
 T_{\rm d}:=\frac{1}{b_m A}\sum_{n=0}^\infty e^{-gn/2}
 =\frac{1}{b_m A(1-e^{-g/2})}<1 .
\end{equation}

For \(n=0,1,\ldots\), set
\[
 \varepsilon_n=e^{-Dn},\qquad \eta_n=\tfrac14 e^{-D(n+1)}.
\]
Choose a finite positive integer \(N_n\) and set
\(\delta_n=A e^{-gn/2}/N_n\), so that
\begin{equation}\label{lc:smallamp}
 C_0\delta_n e^{mDn}\le \eta_n/4 .
\end{equation}
For example, take \(N_n=\lceil16 C_0 A e^D
\exp(((m+1)D-g/2)n)\rceil\).
To specify the blocks explicitly, let
\[
 k_0=0,\qquad k_n=\sum_{\ell=0}^{n-1}N_\ell\quad(n\ge1),
 \qquad I_n=\{k_n+1,\ldots,k_n+N_n\}.
\]
Thus \(I_0=\{1,\ldots,N_0\}\), \(I_1=\{N_0+1,\ldots,N_0+N_1\}\),
and the \(I_n\) partition the positive integers.
For \(i\in I_n\), define
\begin{equation}\label{lc:data}
 \omega_{i,0}(a,b)=\delta_n
 f\!\left(\frac{a}{R_i\varepsilon_n},\frac{b}{R_i}\right),
 \qquad
 \omega_0=\sum_{n=0}^\infty\sum_{i\in I_n}\omega_{i,0}.
\end{equation}
Within each block the packets share their amplitude and aspect ratio.
Their radii \(R_i\) will be chosen one at a time. We have
\[
 \operatorname{supp}\omega_{i,0}
 \subset (R_i\varepsilon_n,2R_i\varepsilon_n)\times(R_i,2R_i).
\]
The substitution \(a=R_i\varepsilon_n v,\ b=R_iw\) gives
\begin{equation}\label{lc:ML}
 M_i:=\int_Q\omega_{i,0}\,dx=\delta_n R_i^2\varepsilon_n,\qquad
 L_i:=\|\omega_{i,0}/h\|_{L^\infty(\Q)}
 =C_f\delta_n R_i^{-m-1}\varepsilon_n^{-m}.
\end{equation}

Having chosen \(R_j\) for \(j<i\), set \(H_i=\sum_{j<i}(L_j+M_j)\),
with \(H_1=0\). For \(i\in I_n\), choose \(R_i>0\) so small that
\begin{equation}\label{lc:radii}
 \begin{gathered}
 R_1<1/40,\qquad R_i<R_{i-1}/4,\quad M_i\le M_{i-1}/2\quad(i\ge2),\\
 L_i\ge i,\qquad C_0H_i R_i\le\eta_n/4\quad(i\ge1).
 \end{gathered}
\end{equation}
This is possible because \(H_i\) is already fixed, and \(M_i\to0\)
and \(L_i\to\infty\) as \(R_i\downarrow0\).
The vertical support intervals are disjoint and
\begin{equation}\label{lc:tail}
 \sum_{j\ge i}M_j\le 2M_i .
\end{equation}
The supports accumulate only at the origin. As each \(I_n\) is finite
and \(\delta_n\to0\), setting \(\omega_0(0,0)=0\) gives
\(\omega_0\in C_c(Q)\), smooth on \(Q\setminus\{0\}\).
Now \(q_0\) is smooth in \(\Q\) and \(L_i\ge i\) makes it unbounded in
every neighborhood of the origin.

\medskip
\noindent\textbf{2. Local classical existence and finite energy.}
We verify local existence for the infinite sum in \eqref{lc:data}.
In the lift, each two-form
\(\Omega_i=\omega_{i,0}(a,b)\,da\wedge db\) extends by zero to a smooth,
compactly supported closed form on \(\mathbb R^d\), since its support
avoids the axes. The uniform limit \(\Omega_0=\sum_i\Omega_i\) is closed
in distributions. The Hodge identity gives a divergence-free velocity
\(U_0\) with \(d(U_0^\flat)=\Omega_0\) by the Cartesian inversion in
Step~1. The Fourier multiplier has size \(O(|\xi|^{-1})\).
Using \(\Omega_0\in L^1\cap L^2\) and \(d>2\), we obtain
\[
 \|U_0\|_2^2
 \lesssim_d \|\Omega_0\|_1^2\int_{|\xi|\le1}|\xi|^{-2}\,d\xi
          +\|\Omega_0\|_2^2<\infty .
\]
The reconstruction commutes with \(O(m+1)\times O(2)\), so the velocity
is radial in each factor. In polar coordinates,
\begin{equation}\label{lc:energy}
 \tfrac12\|U_0\|_2^2
 =\frac{|\mathbb S^m|\,|\mathbb S^1|}{2}
 \int_Q a^m b\,|u_0(a,b)|^2\,da\,db .
\end{equation}

Choose a finite exponent \(p_0>\max\{d,4D/g\}\), put
\(\theta=d/p_0\in(0,1)\), and use inhomogeneous Besov spaces on
\(\mathbb R^d\). For \(i\in I_n\) the lifted support has volume at most
\(C_m R_i^d\varepsilon_n^{m+1}\). Differentiating the bump or either
unit radial vector on this support costs at most \(C/(R_i\varepsilon_n)\).
Consequently, for \(W_i=\delta_n R_i^\theta\varepsilon_n^{(m+1)/p_0}\),
\[
 \|\Omega_i\|_{p_0}\lesssim W_i,\qquad
 \|\nabla\Omega_i\|_{p_0}\lesssim W_i(R_i\varepsilon_n)^{-1}.
\]
For a dyadic frequency projection \(\Delta_j\), \(j\ge0\), these bounds
give \(\|\Delta_j\Omega_i\|_{p_0}\lesssim
W_i\min\{1,2^{-j}/(R_i\varepsilon_n)\}\).
Summing with weights \(2^{j\theta}\) on the two sides of
\(2^j=(R_i\varepsilon_n)^{-1}\), and including the low block, gives
\[
 \|\Omega_i\|_{B^\theta_{p_0,1}}
 \lesssim W_i(R_i\varepsilon_n)^{-\theta}
 =\delta_n e^{2Dn/p_0}.
\]
The radii cancel. Hence
\begin{equation}\label{lc:besov}
 \sum_i\|\Omega_i\|_{B^\theta_{p_0,1}}
 \lesssim \sum_{n\ge0}N_n\delta_ne^{2Dn/p_0}
 = A\sum_{n\ge0}e^{-(g/2-2D/p_0)n}<\infty .
\end{equation}
Biot--Savart gains one derivative on the high frequency blocks.
The low block is bounded in \(L^{p_0}\) by Bernstein's inequality and
\(U_0\in L^2\). Thus \(U_0\in B^{1+d/p_0}_{p_0,1}\).

The critical Besov local existence theorem of Guo, Li and Yin \cite{GLY2016}
gives a unique local Euler solution
\(U\in C([0,T];B^{1+d/p_0}_{p_0,1})\) for some \(T>0\).
The space \(B^{d/p_0}_{p_0,1}\) is an algebra embedded in the bounded
continuous functions. With \(\mathbb P\) the Leray projection,
\[
 \partial_t U=-\mathbb P(U\cdot\nabla U),\qquad
 \nabla P=-(\mathrm{Id}-\mathbb P)(U\cdot\nabla U)
\]
are continuous in time in this space. In particular \(U\) is \(C^1\).
By uniqueness the orthogonal symmetries, including reflections, persist.
Restricting to the positive coordinate section gives \eqref{lc:eq}, since
\(\operatorname{div}U=h^{-1}\Div(hu)\) in \(\Q\).
Reflection symmetry gives the two boundary conditions.

\medskip

\noindent\textbf{3. Transport of the individual packets.}
Let \(\Phi_t\) denote the flow of any classical velocity
solving \eqref{lc:eq} with this datum. Boundedness,
spatial Lipschitz regularity and tangency give a complete
flow on each compact time interval of existence and
preserve \(\Q\) in both time directions.

The potential vorticity \(q=\omega/h\) is transported
as a scalar, whereas \(\omega\) is transported as a
density. More precisely, for every \(z\in\Q\),
\begin{equation}\label{lc:transport}
\begin{aligned}
 \omega(t,\Phi_t z)\det D\Phi_t(z)&=\omega_0(z),\\
 h(\Phi_t z)\det D\Phi_t(z)&=h(z).
\end{aligned}
\end{equation}
Consequently,
\begin{equation}\label{lc:q-transport}
 q(t,\Phi_t z)=q_0(z).
\end{equation}

Indeed, for every smooth closed loop \(\Gamma\)
in the interior, Kelvin's circulation identity gives
\[
 \frac{d}{dt}\oint_{\Phi_t(\Gamma)}u\cdot dx
 =\oint_{\Phi_t(\Gamma)}
 \nabla\bigl(\tfrac12|u|^2-p\bigr)\cdot dx=0.
\]
Applying Green's theorem to material images of disks
\(B\Subset\Q\), we obtain
\[
 \int_{\Phi_t(B)}\omega(t,x)\,dx
 =\int_B\omega_0(z)\,dz.
\]
Changing variables and using continuity of the
vorticity yields the first identity in
\eqref{lc:transport}. The second follows from
\[
 \frac{d}{dt}
 \bigl[h(\Phi_t z)\det D\Phi_t(z)\bigr]
 =\Div(hu)(t,\Phi_t z)\det D\Phi_t(z)=0.
\]
Dividing the two identities gives
\eqref{lc:q-transport}.

For each packet, define
\[
 q_{i,0}=\frac{\omega_{i,0}}h,\qquad
 q_i(t,x)=q_{i,0}(\Phi_t^{-1}(x)),\qquad
 \omega_i(t,x)=h(x)q_i(t,x).
\]
Equivalently,
\[
 \omega_i(t,x)\,dx
 =(\Phi_t)_\#\bigl(\omega_{i,0}(z)\,dz\bigr).
\]
Since all packets are transported by the same flow,
\eqref{lc:transport} and \eqref{lc:q-transport}
imply
\begin{equation}\label{lc:cap}
 \omega=\sum_i\omega_i,\qquad 0\le\omega_i(t,x)\le L_i h(x),
 \qquad \int_Q\omega_i(t,x)\,dx=M_i .
\end{equation}

\medskip
\noindent\textbf{4. Control of the trajectories of half the mass.}
For \(i\in I_n\), let
\[
 \omega_{<i}=\sum_{j<i}\omega_j,\qquad
 \omega_{\ge i}=\sum_{j\ge i}\omega_j,\qquad
 \sigma_i(t)=\int_0^t J(\omega_{<i}(s))\,ds .
\]
The order is that of the initial labels. The argument allows the
relative positions of the packets to change. Since \(F\ge0\), each
\(\sigma_i\) is nondecreasing and \(\sigma_i(0)=0\).
On \(|x|\le10R_i\), estimate \eqref{lc:taylor} gives
\begin{equation}\label{lc:split}
 \begin{aligned}
 u(t,x)&=\sigma_i'(t)(a,-cb)+E_i(t,x),\\
 |E_i(t,x)|&\le 100 C_{\rm lin} H_i R_i^2+
             |\mathcal K\omega_{\ge i}(t,x)|.
 \end{aligned}
\end{equation}

Let \(d\nu_i(z)=M_i^{-1}\omega_{i,0}(z)\,dz\) be the probability measure
on the initial packet. For each label \(z\) set
\begin{align*}
 \tau_i(z)&=1\wedge
 \inf\{t\in[0,1]:|\Phi_t z|\ge10R_i\ \text{or}\ \sigma_i(t)\ge n+1\},\\
 G_i(z)&=\int_0^{\tau_i(z)}|E_i(t,\Phi_t z)|\,dt ,
\end{align*}
with \(\inf\varnothing=+\infty\).
For each \(t\), the pushforward of the labels with \(t<\tau_i(z)\)
is dominated by \(M_i^{-1}\omega_i(t,x)\,dx\) on \(|x|\le10R_i\).
Consequently \eqref{lc:size} and \eqref{lc:cap} give
\begin{align*}
 &\int_{\{t<\tau_i(z)\}}|\mathcal K\omega_{\ge i}(t,\Phi_t z)|\,d\nu_i(z)\\
 &\quad\le \frac1{M_i}\int_{|x|\le10R_i}
              \omega_i(t,x)|\mathcal K\omega_{\ge i}(t,x)|\,dx\\
 &\quad\le\frac{C_K L_i(10R_i)^{m+1}}{M_i}
       \int_Q\omega_{\ge i}(t,y)
       \left(\int_{|x|\le10R_i}\frac{dx}{|x-y|}\right)dy\\
 &\quad\le 60\pi\,10^{m+1}C_K L_i R_i^{m+2}.
\end{align*}
The inner integral is at most \(30\pi R_i\) by splitting at
\(|x-y|=10R_i\). The total mass of \(\omega_{\ge i}\) is at most
\(2M_i\) by \eqref{lc:tail}. Only the density of packet \(i\) enters
the pointwise bound here.

Integrating \eqref{lc:split} up to the stopping times and using
\eqref{lc:ML}, \eqref{lc:smallamp} and \eqref{lc:radii}, we obtain
\begin{equation}\label{lc:average}
 \int G_i\,d\nu_i
 \le C_0 R_i\bigl(H_iR_i+\delta_n e^{mDn}\bigr)
 \le \tfrac12\eta_n R_i .
\end{equation}
Thus \(\mathcal G_i=\{z:G_i(z)\le\eta_n R_i\}\) has
\(\nu_i(\mathcal G_i)\ge1/2\) by Markov's inequality.
For \(z=(a_0,b_0)\in\mathcal G_i\) in the initial packet, write
\((a(t),b(t))=\Phi_t z\). Variation of constants yields, for
\(t\le\tau_i(z)\),
\begin{align*}
 |a(t)-a_0 e^{\sigma_i(t)}|
 &\le \int_0^t e^{\sigma_i(t)-\sigma_i(s)}|E_i(s,\Phi_s z)|\,ds
 \le e^{\sigma_i(t)}\eta_n R_i,\\
 |b(t)-b_0 e^{-c\sigma_i(t)}|
 &\le \int_0^t e^{-c(\sigma_i(t)-\sigma_i(s))}|E_i(s,\Phi_s z)|\,ds
 \le \eta_n R_i .
\end{align*}
Here we used monotonicity of \(\sigma_i\).
Since \(\eta_n e^{Dn}\le1/4\) and
\(\eta_n e^{c(n+1)}\le1/4\), the initial support bounds imply
\begin{equation}\label{lc:track}
 \frac34\le\frac{a(t)}{R_i e^{\sigma_i(t)-Dn}}\le\frac94,\qquad
 \frac34\le\frac{b(t)}{R_i e^{-c\sigma_i(t)}}\le\frac94 .
\end{equation}
In particular, for \(t\le\tau_i(z)\) we have \(\sigma_i(t)\le n+1\), so
\[
 |\Phi_t z|\le\tfrac94\sqrt{e^2+1}\,R_i<10R_i .
\]
By continuity this excludes stopping at the spatial boundary.
Hence the same set of labels, carrying at least \(M_i/2\), satisfies
\eqref{lc:track} throughout the interval before \(\sigma_i\) reaches
\(n+1\), up to time \(1\).

\medskip
\noindent\textbf{5. Strain generated by one packet.}
If \(n\le\sigma_i(t)<n+1\), write \(s=\sigma_i(t)-n\in[0,1)\).
The two length scales in \eqref{lc:track} become
\[
 R_i e^{\sigma_i(t)-Dn}=R_i e^{-cn}e^s,\qquad
 R_i e^{-c\sigma_i(t)}=R_i e^{-cn}e^{-cs}.
\]
The good labels therefore lie in \(R_i e^{-cn}\mathcal R_m\).
By positivity, homogeneity of \(F\), and conservation of packet mass,
\begin{equation}\label{lc:gain}
 \begin{aligned}
 J(\omega_i(t))
 &\ge \frac{M_i}{2}\,(R_i e^{-cn})^{-2}
         \min_{\mathcal R_m}F\\
 &= b_m\,\delta_n R_i^2e^{-Dn}\,R_i^{-2}e^{2cn}
  = b_m\,\delta_n e^{gn},
 \qquad n\le\sigma_i(t)<n+1 ,
 \end{aligned}
\end{equation}
where \(2c-D=g\). This bound is independent of the radius \(R_i\).

\medskip
\noindent\textbf{6. Common strain intervals and summation of the waiting times.}
Define \(B_{-1}(t)=0\) and, for \(n\ge0\),
\[
 B_n(t)=\int_0^t\sum_{\ell=0}^n\sum_{i\in I_\ell} J(\omega_i(s))\,ds .
\]
Each \(B_n\) is nondecreasing. All packets of earlier blocks precede
every \(i\in I_n\), and all predecessors of \(i\) lie in blocks
\(I_0,\ldots,I_n\). Positivity gives the simultaneous bounds
\begin{equation}\label{lc:sandwich}
 B_{n-1}(t)\le\sigma_i(t)\le B_n(t)
 \qquad\text{for every }i\in I_n .
\end{equation}

Set \(t_{-1}=0\). Suppose \(t_{n-1}\) has been chosen with
\(B_{n-1}(t_{n-1})\ge n\). This holds initially for \(n=0\).
Let \(t_n\) be the first \(t\ge t_{n-1}\) with \(B_n(t)\ge n+1\),
taking \(t_n=t_{n-1}\) if this already holds. To prove that this time
exists, observe that for as long as the level has yet to be reached,
\[
 n\le B_{n-1}(t)\le\sigma_i(t)\le B_n(t)<n+1
 \qquad(i\in I_n).
\]
Thus \eqref{lc:gain} holds for all the packets in \(I_n\) at once.
In particular,
\begin{equation}\label{lc:block}
 B_n'(t)\ge\sum_{i\in I_n}J(\omega_i(t))
 \ge b_m N_n\delta_n e^{gn}=b_m A e^{gn/2}.
\end{equation}
This is the role of the blocks. Increasing \(N_n\) makes the individual
error in \eqref{lc:average} small through \eqref{lc:smallamp}, while the
lower bound in \eqref{lc:block} remains fixed.

Since \(B_n(t_{n-1})\ge n\), integration during the wait gives
\[
 B_n(t)\ge n+b_m A e^{gn/2}(t-t_{n-1}).
\]
By induction and \eqref{lc:deadline}, the proposed waiting time satisfies
\[
 \Delta t_n:=\frac{e^{-gn/2}}{b_m A},\qquad
 t_{n-1}+\Delta t_n
 \le\sum_{\ell=0}^n\Delta t_\ell\le T_{\rm d}<1 .
\]
The entire waiting interval is therefore available under the assumption
of existence on \([0,1]\). The lower bound forces \(B_n\) to reach the
level by its end. Thus \(t_n-t_{n-1}\le\Delta t_n\), and we have proved that
\(t_n\le T_{\rm d}\) and \(B_n(t_n)\ge n+1\) for every \(n\).

Finally apply \eqref{lc:comparison} to the finite sum of all packets
in blocks \(I_0,\ldots,I_n\), using \eqref{lc:cap}. For every \(n\),
\[
 n+1\le B_n(t_n)\le B_n(T_{\rm d})
 \le\int_0^{T_{\rm d}}\partial_a u_a(t,0,0)\,dt .
\]
The right-hand side is finite by continuity of the velocity gradient
at the corner on the compact time interval \([0,T_{\rm d}]\).
Letting \(n\to\infty\) gives a contradiction.
\end{proof}

\section{Finite-time breakdown for the incompressible Euler equations}
\label{sec:euler-conclusion}

The depth \(h(a,b)=a^m b\) is the Jacobian factor in polar coordinates
on \(\mathbb R^{m+1}\times\mathbb R^2\). The construction above therefore gives an Euler flow in dimension \(d=m+3\).
As \(m\) ranges over the integers greater than one, this accounts for
every dimension \(d\ge5\).

We consider classical solutions with \(U\in C^1([0,T)\times\mathbb R^d)
\cap C([0,T);L^2(\mathbb R^d))\) and continuous pressure gradient, for
which \(U\) and \(\nabla U\) are bounded on each
\([0,T']\times\mathbb R^d\) with \(T'<T\).

\begin{theorem}[Finite-time breakdown of Euler flows with dimension $d\ge5$]
\label{thm:euler-breakdown}
For every integer \(d\ge5\), there exists a divergence-free,  $\mathbb{S}^m\times\mathbb{S}^{\ell}$ symmetric,
swirl-free initial velocity field
\[
 U_0\in C^1(\mathbb R^d)\cap L^2(\mathbb R^d)
\]
whose vorticity is continuous, compactly supported and smooth away from
the origin, such that the incompressible Euler equations
\[
 \partial_t U+(U\cdot\nabla)U=-\nabla P,\qquad
 \operatorname{div}U=0,\qquad U(0)=U_0
\]
admit a unique local classical solution with finite maximal lifespan
\(0<T_*<\infty\). Moreover,
\[
 \int_0^{T_*}\|\nabla U(t)\|_{L^\infty(\mathbb R^d)}\,dt=\infty.
\]
In particular,
\[
 \limsup_{t\uparrow T_*}\|\nabla U(t)\|_{L^\infty(\mathbb R^d)}
 =\infty .
\]
\end{theorem}

\begin{proof}
Fix \(d\ge5\) and set \(m=d-3\). Write
\(Z=(X,Y)\in\mathbb R^{d-2}\times\mathbb R^2\) and
\((a,b)=(|X|,|Y|)\). For the datum constructed in the proof of
Theorem \ref{thm}, the lifted velocity and vorticity two-form are,
for \(ab>0\),
\[
 U_0(Z)=\left(u_{0,a}(a,b)\frac{X}{a},\,
               u_{0,b}(a,b)\frac{Y}{b}\right),\qquad
 \Omega_0=d(U_0^\flat)=\omega_0(a,b)\,da\wedge db .
\]
Each initial packet is supported away from both axes, and the supports
accumulate only at the origin. Thus \(\Omega_0\) is a locally finite sum
of smooth two-forms off the origin. Since \(|da\wedge db|=1\) for \(ab>0\)
and \(\omega_0(0,0)=0\), it extends continuously by zero at the origin,
even though \(q_0=\omega_0/(a^{d-3}b)\) is unbounded there.

The critical Besov estimate for the packets and the Biot--Savart
reconstruction give, for some finite \(p>d\) and \(\theta=d/p\in(0,1)\),
\[
 \operatorname{div}U_0=0,\qquad
 U_0\in L^2(\mathbb R^d)\cap B^{1+\theta}_{p,1}(\mathbb R^d)
 \subset C_b^1(\mathbb R^d).
\]
Let \(T_B>0\) denote the maximal lifespan in \(B^{1+\theta}_{p,1}\).
The critical Besov local theory gives a unique solution in this space
and a common positive existence time for initial data in each bounded
set \cite{GLY2016}.
The embedding \(B^\theta_{p,1}\hookrightarrow C_b\) and the projected
Euler equation give continuous \(\partial_t U\) and \(\nabla P\).

On every compact time interval in \([0,T_B)\), the flow transports the
vorticity two-form, so its support stays in a fixed ball. The velocity
agrees with its decaying Biot--Savart reconstruction, since their difference
is harmonic and belongs to \(L^p\). In particular, \(U=O(|Z|^{1-d})\)
at infinity uniformly on that interval, and \(U\) is continuous in time
into \(L^2\). Taking the \(L^2\) inner product of the projected equation
with \(U\) gives \(\|U(t)\|_2=\|U_0\|_2\).

Uniqueness preserves equivariance under \(O(d-2)\times O(2)\), including
reflections. Consequently the velocity remains radial in each factor.
Its radial components satisfy
\[
 0=\operatorname{div}U
 =\frac{1}{a^m b}\bigl(\partial_a(a^m b\,u_a)+
                       \partial_b(a^m b\,u_b)\bigr),
 \qquad
 \partial_t u+(u\cdot\nabla)u=-\nabla p_{\mathrm{rad}}
\]
in the open quadrant, where \(p_{\mathrm{rad}}\) is the restriction of the
pressure. Restriction to a fixed coordinate section gives a \(C^1\)
velocity up to the axes, with \(u_a(t,0,b)=u_b(t,a,0)=0\).
If \(T_B>1\), this would give a classical lake solution on \([0,1]\),
contrary to Theorem \ref{thm}. Hence \(0<T_B\le1\).

\smallskip
\noindent\emph{Continuation at the critical regularity.}
Suppose that \(M=\int_0^{T_B}\|\nabla U(t)\|_\infty\,dt<\infty\).
Put \(H=DU\) and \(\mathcal B=B^\theta_{p,1}(\mathbb R^d)\). Differentiating
Euler in distributions gives
\[
 (\partial_t+U\cdot\nabla)H=-H^2-D^2P=:F,\qquad
 -\Delta P=\operatorname{tr}(H^2).
\]
The double Riesz transforms are bounded on \(\mathcal B\). The product
estimate in \(\mathcal B\), which follows from first differences since
\(0<\theta<1\), therefore gives
\[
 \|F(t)\|_{\mathcal B}
 \le C\|H(t)\|_\infty\|H(t)\|_{\mathcal B}.
\]
Write \(\Phi_{s,t}\) for the flow from time \(t\) back to time \(s\).
It preserves volume and has Lipschitz constant at most \(e^M\).
Composition with \(\Phi_{s,t}\) is thus an isometry on \(L^p\) and has
norm at most \(e^M\) on \(W^{1,p}\). Real interpolation gives
\[
 \|f\circ\Phi_{s,t}\|_{\mathcal B}
 \le C e^{\theta M}\|f\|_{\mathcal B},
 \qquad \mathcal B=(L^p,W^{1,p})_{\theta,1}.
\]
Since \(H\) and \(F\) are continuous and the flow is \(C^1\), the
transport equation gives the characteristic formula
\[
 H(t)=H(0)\circ\Phi_{0,t}+\int_0^t F(s)\circ\Phi_{s,t}\,ds .
\]
Combining the two estimates yields
\[
 \|H(t)\|_{\mathcal B}\le C_M\left(
 \|H(0)\|_{\mathcal B}+\int_0^t
 \|H(s)\|_\infty\|H(s)\|_{\mathcal B}\,ds\right).
\]
Gronwall's inequality bounds \(\|H(t)\|_{\mathcal B}\) uniformly up to
\(T_B\). Bernstein's inequality on the low frequency block and energy
conservation give
\[
 \|U(t)\|_{B^{1+\theta}_{p,1}}
 \le C\bigl(\|U_0\|_2+\|H(t)\|_{\mathcal B}\bigr).
\]
Restarting sufficiently close to \(T_B\) now extends the solution past
\(T_B\), a contradiction. Hence the integral diverges at \(T_B\).

Finally, for any classical solution \(V\) with the same data, the
energy estimate for \(W=V-U\) gives
\[
 \frac12\frac{d}{dt}\|W\|_2^2
 =-\int_{\mathbb R^d} ((W\cdot\nabla)U)\cdot W\,dZ
 \le \|\nabla U\|_\infty\|W\|_2^2 .
\]
Thus \(V=U\) on their common lifespan. A classical extension through \(T_B\) would have
bounded gradient on \([0,T_B]\), contradicting the divergence just proved.
Hence \(T_*=T_B\), and the asserted limit superior follows.
\end{proof}

\paragraph{The role of the dimension.}
At the origin the Euler velocity gradient has the form
\[
 DU(t,0)=\partial_a u_a(t,0,0)\,
 \operatorname{diag}\!\left(I_{d-2},-\tfrac{d-2}{2}I_2\right).
\]
Indeed, equivariance makes each diagonal block scalar and incompressibility
fixes their ratio. Thus the strain at the corner of the quadrant is an
eigenvalue of the Euler velocity gradient. The exponent governing the
packet gain is \(g=(m-1)/2=(d-4)/2\). The resulting bounds on the times
between successive strain levels are proportional to \(e^{-(d-4)n/4}\),
which is summable precisely when \(d>4\).



\medskip

\paragraph{AI Use Disclosure.} During the final stage of this research, the author used ChatGPT  as an auxiliary tool to assist with mathematical discussions, checking arguments, language editing, and improving the clarity and presentation of the manuscript. The author takes full responsibility for the mathematical results, arguments, and conclusions presented in this paper.



\end{document}